\documentclass[12pt]{amsart}
\usepackage[T1]{fontenc}
\usepackage{lmodern,amsmath,amssymb,amsthm}
\usepackage[margin=1in]{geometry}
\usepackage{tikz}
\usepackage[hidelinks,bookmarksopen,bookmarksnumbered]{hyperref}
\hypersetup{pdftitle={3t-2 colours suffice}}
\newtheorem*{theorem}{Theorem}
\newtheorem*{steinerconjecture}{Steiner's conjecture}
\newcounter{claim}

\newcommand{\mc}[1]{\mathcal{#1}}

\newcommand{\claim}[1]{%
  \par\medskip\noindent\refstepcounter{claim}%
  \textup{(\theclaim)}\enspace\emph{#1}\par\nobreak\smallskip
 }
\title{$3t-2$ colours suffice}
\author{Sergey Norin}
\date{}

\begin{document}
\raggedbottom

\begin{abstract}
	 We prove that if a graph $G$ has no
	$K_{t+1}$ minor for an integer $t \geq 1$, then $\chi(G)\le 3t-2$. The proof was obtained by GPT-6.3 Astra and builds on
	an argument of Reed and Seymour for fractional colouring.
\end{abstract}
\maketitle

\section{Introduction}

For an integer $t\ge1$, how large
can $\chi(G)$ be if a  graph $G$ has no $K_{t+1}$ minor?
In 1943 Hadwiger~\cite{H} conjectured that $t$ colours
always suffice. For more than eighty years, Hadwiger's conjecture was one of the central open problems in graph theory. See~\cite{Seymour} for a survey and~\cite{OPW} for a detailed overview of the recent progress.

Most of the recent results related to Hadwiger's conjecture have been AI assisted. In October 2026 OpenAI~\cite{OAI}
announced a disproof of the conjecture. Extending OpenAI's construction,
Ryan~\cite{Ryan} obtained graphs $G$ with no $K_{t+1}$
minor and $\chi(G)=(3/2+o(1))t$ for arbitrarily large $t$. In~\cite{NS}   Steiner and I presented a proof of the \emph{linear
Hadwiger conjecture}, which asserts that there is an absolute constant
$c$ such that every graph $G$ with no $K_{t+1}$ minor satisfies
$\chi(G)\le ct$. Wood~\cite{W} showed that one can take $c=1\,118\,430$.
Peng and Wu~\cite{PengWu} proved that every graph $G$
with no $K_{t+1}$ minor satisfies $\chi(G)<44.210\,t$.
Most recently, Oum, Postle and Wood~\cite{OPW} showed
that every such graph is $30t$-colourable. 

We present a short proof of the linear Hadwiger conjecture with constant $c=3$.

\begin{theorem}
Let $t\ge1$ be an integer. If a graph $G$ has no
$K_{t+1}$ minor, then
\[
                         \chi(G)\le 3t-2.
\]
\end{theorem}

The proof builds on the fractional colouring argument of Reed and
Seymour~\cite{RS}. It is shockingly simple, self-contained and only two pages long. It is also shockingly close to Reed and Seymour's proof of the bound $\chi_f(G) \le 2t$ for every graph $G$ with no $K_{t+1}$ minor.
The only major innovation is replacing the single complete minor model tracked in the Reed--Seymour argument by two overlapping ones.

\subsection*{AI disclosure.} The proof was unexpectedly discovered by GPT-6.3 Astra, while the author was testing various approaches to improving the upper bound on the Hadwiger constant $c$ discussed above, which included attempts to modify  the proof in~\cite{RS}. The proof was rewritten and verified by the author. GPT-6.3 Astra  produced the figure from the author's description and assisted in proofreading.

\section{Proof of the theorem}
As noted in the introduction, 
we follow the proof of Reed and Seymour~\cite{RS}, building two overlapping
complete models instead of one.

Suppose for a contradiction that $G$ has no $K_{t+1}$ minor and is not
$(3t-2)$-colourable. Let $S$ be a set of $3t-2$ colours.

A \emph{complete model} in $G$ is a family $\mc{X}$ of pairwise disjoint
nonempty vertex sets such that
\begin{itemize}
\item $G[X]$ is connected for every $X \in \mc{X}$, and
\item every two sets in $\mc{X}$ \emph{touch}, i.e. for every pair of
distinct $X,Y \in \mc{X}$ there exist $x \in X$ and $y \in Y$ such that
$xy \in E(G)$.
\end{itemize}
Contracting the sets in a complete model $\mc{X}$ thus produces a complete minor in $G$ of size $
|\mc{X}|$.
As $G$ has no $K_{t+1}$ minor we have $|\mc{X}| \leq t$ for every complete model $\mc{X}$ in $G$.

We choose complete models $\mc{A}$ and $\mc{B}$ in $G$, pairwise disjoint \emph{palettes} $\{L_{A}\}_{A \in \mc{A}}$ and $\{L'_{B}\}_{B \in \mc{B}}$ consisting of subsets of $S$ and a set $C \subseteq V(G)$ such that \begin{itemize} 
	\item $|L_A| \leq 2$ for every $A \in \mc{A}$ and $|L'_B|=1$ for every $B \in \mc{B}$,
	\item $C$ is disjoint from $\bigcup_{A \in \mc{A}} A$ and $\bigcup_{B \in \mc{B}} B$,
	\item there exists no proper colouring $\phi: C \to S$ such that \begin{itemize}
		\item for every $A \in \mc{A}$, $\phi(v) \not \in L_A$ for every $v \in C$ with a neighbour in $A$, and
		\item for every $B \in \mc{B}$, $\phi(v) \not \in L'_B$ for every $v \in C$ with a neighbour in $B$.
\end{itemize}	
\end{itemize}
Among all such choices, first minimise $|C|$, then minimise $|\mathcal A|+|\mathcal B|$,
and finally maximise $\sum_{A \in \mc{A}}|L_A|$, subject to the preceding choices.
Importantly, we allow models $\mc{A}$ and $\mc{B}$ to overlap.

We call the colouring $\phi: C \to S$ as above \emph{admissible}. We proceed via a series of claims.

\claim{Such a choice exists.}

Indeed, take $\mathcal A=\mathcal B=\varnothing$ and $C=V(G)$.

\claim{\label{cl:connected} $G[C]$ is connected.}
If $G[C]$ were disconnected, each of its components would
have an admissible colouring by the minimality of $|C|$. Together these would give an admissible
colouring of $G[C]$.

\claim{\label{cl:touch}Every member of $\mathcal A$ and every member
of $\mathcal B$ touches $C$.}

Deleting a member with no neighbour in $C$ together with its palette
would leave all restrictions on $C$ unchanged, contrary to the
minimality of $|\mathcal A| + |\mathcal B|$.

\claim{\label{cl:colour} There exists $\gamma \in S$ that belongs to no palette.} 

By \eqref{cl:connected} and \eqref{cl:touch}, adjoining $C$ to either
family gives a complete model of $G$, which cannot have size more than $t$, as noted above.
Hence
\[
          \sum_{A \in \mc{A}}|L_A| + \sum_{B \in \mc{B}}|L'_B| \leq   2|\mathcal A|+|\mathcal B| \le 3(t-1)=|S|-1.
\]
Thus \eqref{cl:colour} holds.

\claim{\label{cl:max} $|L_A|=2$ for every $A \in \mc{A}$.}

If $|L_A| \leq 1$, we could add $\gamma$ to $L_A$, contradicting the maximality of $\sum_{A \in \mc{A}}|L_A|$.

\claim{\label{cl:miss} No vertex of $C$ has a neighbour in every member
of $\mathcal A$, and the same holds for $\mathcal B$.}

Suppose without loss of generality that $x\in C$ has a neighbour in every member of $\mc{A}$. Then we may adjoin $\{x\}$ to  $\mc{A}$ with palette
$L_{\{x\}} =\{\gamma\}$.
By the minimality of $|C|$, $G[C\setminus\{x\}]$ has an admissible
colouring for the new families. No neighbour of $x$ in $C$ receives
$\gamma$, and $\gamma$ belongs to no original palette. Giving $x$
colour $\gamma$ therefore yields an admissible colouring of $G[C]$,
a contradiction. 

\par\medskip
\noindent\makebox[\linewidth][c]{%
\begin{tikzpicture}[
    x=.009\linewidth,y=.01165\linewidth,line cap=round,line join=round,
    every node/.style={inner sep=0pt},
    set label/.style={font=\LARGE},
    auxiliary/.style={line width=.65pt,draw=#1!70!white,
                      fill=#1,fill opacity=.105},
    selected/.style={line width=1.1pt,draw=#1,fill=#1!17!white},
    edge/.style={draw=slate!72,line width=.76pt},
    vertex/.style={circle,fill=slate,minimum size=4pt},
    on path/.style={circle,draw=#1!68!black,line width=.6pt,
                    fill=#1,minimum size=8.7pt}
  ]
  \definecolor{sea}{HTML}{12628C}
  \definecolor{clay}{HTML}{B84C19}
  \definecolor{slate}{HTML}{47596A}
  \definecolor{cobalt}{HTML}{2349A5}
  \definecolor{tealblue}{HTML}{00AFBE}
  \definecolor{orangeB}{HTML}{ED681B}
  \node[set label,text=sea] at (-3.2,0) {$\mc{A}$};
  \node[set label,text=clay!55!orangeB] at (103.2,0) {$\mc{B}$};
  \foreach \sign/\ink/\letter in {1/sea/A,-1/clay/B}{
    \begin{scope}[shift={(50,0)},xscale=\sign,shift={(-50,0)}]
      \foreach \side in {1,-1}{
        \begin{scope}[yscale=\side]
          \path[auxiliary=\ink]
            (5.7,13.2) .. controls (6.5,18.8) and (19,20.3) .. (29,20.8)
            .. controls (40,21.4) and (53.8,22.6) .. (53.8,16.7)
            .. controls (53.8,11.5) and (39.5,12.1) .. (28,12.1)
            .. controls (16,12.1) and (5,7.8) .. cycle;
        \end{scope}
      }
      \path[selected=\ink]
        (3.9,0) .. controls (3.9,5.3) and (7.6,8.5) .. (12.2,8.5)
        .. controls (16.5,8.5) and (18,4.7) .. (18,0)
        .. controls (18,-4.7) and (16.5,-8.5) .. (12.2,-8.5)
        .. controls (7.6,-8.5) and (3.9,-5.3) .. cycle;
      \node[text=\ink!82!black,font=\Large] at (8.6,0) {$\letter$};
    \end{scope}
  }
  \path[draw=slate!68,fill=slate!4,line width=.75pt]
    (20.8,0) .. controls (20.8,9.5) and (30,9.2) .. (50,9.2)
    .. controls (70,9.2) and (79.2,9.5) .. (79.2,0)
    .. controls (79.2,-9.5) and (70,-9.2) .. (50,-9.2)
    .. controls (30,-9.2) and (20.8,-9.5) .. cycle;
  \node[set label,text=slate!85!black] at (26.65,4.85) {$C$};
  \foreach \sign in {1,-1}{
    \begin{scope}[shift={(50,0)},xscale=\sign,shift={(-50,0)}]
      \draw[edge] (8.8,13.7) .. controls (-1.9,9.1) and (-1.9,-9.1) .. (8.8,-13.7);
      \foreach \side in {1,-1}{
        \begin{scope}[yscale=\side]
          \draw[edge] (8.8,13.7) -- (16.5,15.4) -- (29.5,14.55)
            -- (40.4,17.15) -- (50,16.7)
            (16.5,15.4) -- (12,5.5) -- (14.65,0);
          \foreach \point in {(8.8,13.7),(16.5,15.4),(29.5,14.55),(40.4,17.15),(12,5.5)}
            \node[vertex] at \point {};
        \end{scope}
      }
      \draw[edge] (29.5,14.55) -- (34.4,5.9) -- (32.143,0)
                   (34.4,5.9) -- (39.286,0)
                   (40.4,-17.15) -- (37.25,-5.75) -- (39.286,0);
      \node[vertex] at (34.4,5.9) {};
      \node[vertex] at (37.25,-5.75) {};
      \draw[black!85,line width=1pt] (14.65,0) -- (25,0);
      \node[vertex,fill=black!85,minimum size=4.8pt] at (14.65,0) {};
    \end{scope}
  }
  \foreach \y in {16.7,-16.7} \node[vertex] at (50,\y) {};
  \draw[black!90,line width=1.15pt] (25,0) -- (75,0)
    node[midway,above=5.3pt] {$P$};
  \foreach \i/\ink in {0/orangeB,1/cobalt,2/tealblue,3/cobalt,4/tealblue,5/cobalt,6/tealblue,7/cobalt}
    \node[on path=\ink] at ({25+50*\i/7},0) {};
  \foreach \i/\sub in {0/0,1/1,6/{m-1},7/m}
    \node at ({25+50*\i/7},-3.05) {$x_{\sub}$};
\end{tikzpicture}%
}\par\nobreak\smallskip

\claim{\label{cl:path} There exist $A\in\mathcal A$, $B\in\mathcal B$
and an induced path $P=x_0\ldots x_m$ in $G[C]$ with $m\ge1$ such
that $x_0$ is the only vertex of $P$ with a neighbour in $A$ and
$x_m$ is the only vertex of $P$ with a neighbour in $B$.}

By \eqref{cl:connected} and \eqref{cl:touch}, we may choose a minimal
nonempty set $T\subseteq C$ such that $G[T]$ is connected and $T$
touches every member of both families. By \eqref{cl:miss}, $|T|\ge2$.
Let $x$ be a leaf of a spanning tree of $G[T]$. Since
$G[T\setminus\{x\}]$ is connected, the minimality of $T$ implies
that some member of one of the families has $x$ as its only
neighbour in $T$.

We may assume that this member is $A\in\mathcal A$. (The case when it belongs to $\mc{B}$ is symmetric.)
By \eqref{cl:miss}, there exists $B\in\mathcal B$ such that $x$ has
no neighbour in $B$. Take a shortest path $P$ in $G[T]$ from $x$ to a
vertex with a neighbour in $B$. This path satisfies \eqref{cl:path}.

\medskip
Choose $A$, $B$ and $P$ as in \eqref{cl:path}, and let
$D=C\setminus V(P)$. Replace $A$ in $\mathcal A$ by $A\cup V(P)$
and $B$ in $\mathcal B$ by $B\cup V(P)$, keeping their palettes.
The subgraphs induced by both enlarged sets in $G$ are connected since $x_0$ has a neighbour in $A$
and $x_m$ has a neighbour in $B$. Thus $\mc{A}$ and $\mc{B}$ remain complete models.

Since $|D|<|C|$, the minimality of $|C|$ gives an admissible colouring of
$G[D]$ for the families obtained by enlarging $A$ and $B$. As we have only enlarged
two sets without changing their palettes, this colouring respects all
the original restrictions on $D$. Moreover, every vertex of $D$ with
a neighbour on $P$ has a neighbour in \emph{both} enlarged sets and
so avoids both palettes.

We extend this colouring to $C$ to obtain the final contradiction as follows:

Give $x_0$ the colour in $L'_{B}$ and colour
$x_1,\ldots,x_m$ alternately with the two colours in $L_A$. (This uses \eqref{cl:max}.) This properly colours $P$ since $P$ is induced and
the palettes are disjoint. No edge between $P$ and $D$ is
monochromatic, as the colouring of $D$ is admissible. By \eqref{cl:path}, $x_0$ has no neighbour in $B$ and
none of $x_1,\ldots,x_m$ has a neighbour in $A$. All other palettes
are disjoint from the two used on $P$. Thus we have an admissible
colouring of $G[C]$ for the original families, a contradiction.

\section{Concluding remarks}
\begin{itemize}
\item 	
The main outstanding open question is to determine the minimum constant $c$ such that $\chi(G) \leq ct$ for every graph $G$ with no $K_{t+1}$ minor. By the results of Ryan~\cite{Ryan} and this paper we have $3/2 \leq c \leq 3$. Steiner~\cite{Steiner} (essentially) conjectured that the lower bound is correct.

\begin{steinerconjecture}
Let $t\ge1$ be an integer. If a graph $G$ has no $K_{t+1}$ minor, then
\[
    \chi(G)\le \left\lceil\frac{3t}{2}\right\rceil.
\]
\end{steinerconjecture}
\item The methods of the paper appear not to extend to list colouring. The best current upper bound is due to Oum, Postle and Wood~\cite{OPW}, who have shown that $\chi_{\ell}(G) \leq 34t$ for every graph $G$ with no $K_{t+1}$ minor.
\end{itemize}

\end{document}